\pdfoutput=1

\documentclass[11pt,a4paper,reqno]{amsart}
\usepackage[T1]{fontenc}
\usepackage{lmodern}
\usepackage[margin=29mm,top=26mm,bottom=28mm,headheight=14pt,headsep=8mm]{geometry}
\usepackage{amssymb,mathtools,microtype,booktabs,needspace}
\usepackage{tikz}
\definecolor{ink}{HTML}{142C45}
\definecolor{sea}{HTML}{006F70}
\definecolor{muted}{HTML}{526579}
\definecolor{ochre}{HTML}{AE4B20}
\usepackage[colorlinks=true,linkcolor=sea,citecolor=sea,urlcolor=sea]{hyperref}
\hypersetup{
  pdftitle={The Aleksandrov projection problem for convex lattice polygons},
  pdfauthor={Qiushuang Liu, Ning Zhang},
  pdfsubject={Classification of origin-symmetric convex lattice polygons by projection counts},
  pdfkeywords={discrete tomography, lattice polygons, projection counts, discrete covariogram}
}

\theoremstyle{plain}
\newtheorem{lem}{Lemma}[section]
\newtheorem{mainthm}[lem]{Theorem}
\newtheorem{question}[lem]{Problem}
\newtheorem{prop}[lem]{Proposition}
\newtheorem{cor}[lem]{Corollary}
\newenvironment{acknowledgments}{\section*{Acknowledgments}}{\par}
\newcommand{\Z}{\mathbb{Z}}
\newcommand{\R}{\mathbb{R}}
\newcommand{\ct}{\operatorname{conv}}
\newcommand{\inte}{\operatorname{int}}
\newcommand{\area}{\operatorname{area}}
\newcommand{\GL}{\mathrm{GL}}
\newcommand{\pts}[1]{#1_{\Z}}

\newcommand{\step}[1]{\par\smallskip\noindent\textit{#1.}\enspace}
\newcommand{\pc}{\mathcal N}
\newcommand{\gridbox}{\draw[step=1,black!18,line width=.35pt](-2,-2) grid (2,2);}
\newcommand{\corepts}{\foreach \p in {(0,0),(1,0),(-1,0),(0,1),(0,-1),(-1,1),(1,-1)}\fill[ink] \p circle (2.0pt);}
\newcommand{\drawGG}[3]{\begin{tikzpicture}[scale=.77]\gridbox
 \draw[fill=sea!7,draw=sea,line width=.95pt]#1--cycle;
 \corepts\foreach \p in {#2}\fill[ochre]\p circle (2.5pt);
 \node[below,ink] at (0,-2.15) {$#3$};\end{tikzpicture}}

\title[Projection counts of convex lattice polygons]
  {The Aleksandrov projection problem\\for convex lattice polygons}
\author{Qiushuang Liu}
\address{Qiushuang Liu, School of Mathematics and Statistics,
  Huazhong University of Science and Technology, 1037 Luoyu Road,
  Wuhan, Hubei 430074, China}
\email{d202580018@hust.edu.cn}
\author{Ning Zhang}
\address{Ning Zhang, School of Mathematics and Statistics,
  Huazhong University of Science and Technology, 1037 Luoyu Road,
  Wuhan, Hubei 430074, China}
\email{nzhang2@hust.edu.cn}
\date{}

\begin{document}
\begin{abstract}
Let $P$ be an origin-symmetric convex lattice polygon in the plane. For each nonzero integer vector $u$, count the lines parallel to $u$ that contain a lattice point of $P$. We prove that these counts determine $P$ within this class unless the smallest count is five and the largest is eleven. In that case exactly three polygons have the given counts in fixed coordinates. A single unimodular map takes them to the three examples of Gardner, Gronchi and Zong. We recover a common lattice basis from the counts and show that the vertices of two distinct solutions alternate on their joint convex hull. Second differences of the discrete covariogram at primitive shifts force this hull to be an octagon.
\end{abstract}
\maketitle

\section{Introduction}
The Aleksandrov projection theorem recovers a centrally symmetric convex body with known center from the volumes of its orthogonal projections onto hyperplanes \cite[Theorem~3.3.6]{Gardner}. In the plane the projections are intervals, and the result follows directly from the support function.

\begin{mainthm}[Aleksandrov, planar case]\label{classical}
Let $K,L\subset\R^2$ be origin-symmetric convex bodies. If their orthogonal projections onto every line through the origin have the same length, then $K=L$.
\end{mainthm}
\begin{proof}
For any unit vector $v$, the projection of $K$ onto $\R v$ has length $2\max_{p\in K}\langle v,p\rangle$. The two bodies thus have the same support function. Each body is the intersection of the closed half-planes given by this function.
\end{proof}

For a lattice polygon, we project its lattice points and count the distinct images. These points can leave gaps in the interval, so the count need not determine its length.

By a \emph{convex lattice polygon} we mean the two-dimensional convex hull of a finite subset of $\Z^2$. Write $\pts P=P\cap\Z^2$. We call $P$ \emph{origin-symmetric} if $P=-P$. For $u\in\Z^2\setminus\{0\}$, let
\[
 \pc_P(u)=|\pi_{u^\perp}(\pts P)|,
\]
where $\pi_{u^\perp}$ is orthogonal projection onto the line perpendicular to $u$. Each line parallel to $u$ that meets $\pts P$ gives one image point. Since $\pc_P(u)$ depends only on the direction of $u$, it is enough to consider \emph{primitive} vectors, those with coprime coordinates.

\begin{question}[Planar classification]\label{problem}
Which distinct origin-symmetric convex lattice polygons have the same projection counts in every lattice direction?
\end{question}

Gardner, Gronchi and Zong \cite[Fig.~4]{GGZ} found three such polygons, each with eleven lattice points. Zhou \cite{Zhou} classified the examples with at most seventeen points. Xiong \cite{Xiong} proved uniqueness in the strip $|y|\le2$ when the number of points is not eleven. Gardner raised the question of uniqueness up to translation for centrally symmetric convex lattice sets in the plane with sufficiently many points \cite[Section~7]{Spencer}. Gu and Si \cite{GuSi} proposed an algorithm based on a coordinate matrix. R.~Zhang \cite[Theorems~4.1 and~4.4]{RZhang} studied noncongruent pairs that lie in this strip or have minimum projection count at most five. N.~Zhang \cite{Zhang} proved uniqueness if the counts also agree for $2K$ and $2L$.

We use only the counts for $K$ and $L$, with no bound on their lattice width or number of lattice points. We apply one change of coordinates to both polygons.

\Needspace{14\baselineskip}
\begin{mainthm}\label{main}
Let $K=-K$ and $L=-L$ be convex lattice polygons in $\R^2$. Suppose that
\[
 \pc_K(u)=\pc_L(u)\qquad
 (u\in\Z^2\setminus\{0\}).
\]
Then either $K=L$ or some $M\in\GL(2,\Z)$ satisfies
\[
 \{MK,ML\}=\{P_1,P_2\},
\]
where
\begin{align*}
 P_1&=\ct\{\pm(2,0),\ \pm(-1,2)\},&
 P_2&=\ct\{\pm(0,2),\ \pm(-2,1)\},\\[-2pt]
 P_3&=\ct\{\pm(-2,2),\ \pm(1,1)\}.
\end{align*}
Conversely, $P_1,P_2,P_3$ have the same projection counts. For any two of them, a single unimodular map takes the pair to $\{P_1,P_2\}$.
\end{mainthm}
\begin{figure}[htbp]
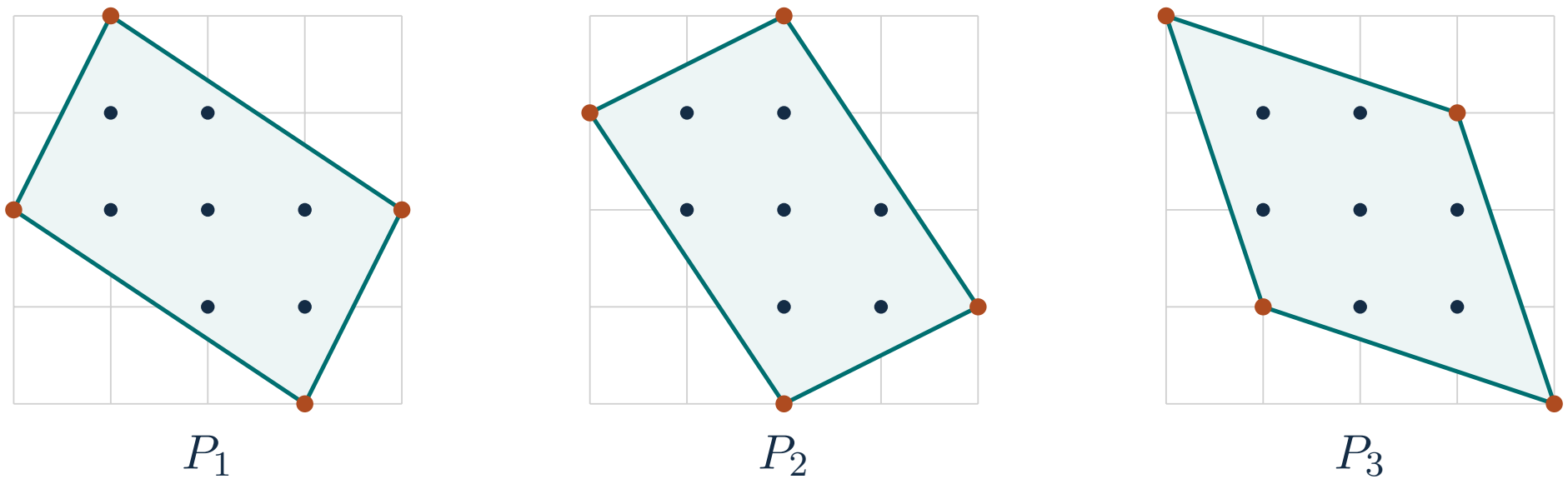

\centering
\drawGG{(2,0)--(-1,2)--(-2,0)--(1,-2)}{(2,0),(-2,0),(-1,2),(1,-2)}{P_1}
\hspace{11mm}
\drawGG{(0,2)--(-2,1)--(0,-2)--(2,-1)}{(0,2),(0,-2),(-2,1),(2,-1)}{P_2}
\hspace{11mm}
\drawGG{(-2,2)--(-1,-1)--(2,-2)--(1,1)}{(-2,2),(2,-2),(1,1),(-1,-1)}{P_3}
\caption{The three examples of Gardner, Gronchi and Zong \cite[Fig.~4]{GGZ} on the unit grid in $[-2,2]^2$. The polygons share the seven dark points. The four larger dots in each plot mark its vertices.}\label{fig:triple}
\end{figure}

Call a function $\pc$ on $\Z^2\setminus\{0\}$ \emph{realizable} if $\pc=\pc_P$ for some origin-symmetric convex lattice polygon $P$. By Corollaries~\ref{fiber} and~\ref{extrema}, each realizable $\pc$ has a unique solution in fixed coordinates except when
\[
   \min_{u\ne 0}\pc(u)=5,\qquad \max_{u\ne 0}\pc(u)=11.
\]
In this case there are three.

\step{Proof outline}
We first choose coordinates in which both polygons have a lattice point on every integer level between their extremes on each axis (Section~\ref{sec:basis}). We then add supporting lines until each corner of the region they bound belongs to at least one polygon. At a corner that belongs to just one polygon, we count the missing levels in two ways. One count is convex in an integer parameter and the other is concave. They agree up to the first contact with a supporting line, so the count is linear on that range. This forces the cut at the corner to have a unit intercept (Section~\ref{sec:cut}).

If the polygons differ, their vertices alternate on the boundary of their joint convex hull (Section~\ref{sec:alt}). To rule out twelve or more vertices, we compare adjacent columns of lattice points by taking second differences of the discrete covariogram at primitive shifts (Section~\ref{sec:col}). This leaves an octagon. In Section~\ref{sec:end} we find its edge lengths and count the solutions.

\section{Choosing common lattice coordinates}\label{sec:basis}
Let $P$ be an origin-symmetric convex lattice polygon. We write a linear form $x$, or \emph{covector}, as a row vector. An integer covector is primitive if its entries are coprime. Two integer covectors $x,y$ give \emph{unimodular coordinates} if the matrix with rows $x,y$ has determinant $\pm1$. For a primitive covector $x$ put
\[
 h_P(x)=\max_{p\in P}x(p),\qquad
 F_P(x)=\tfrac12\bigl(|x(\pts P)|-1\bigr).
\]
By symmetry, $F_P(x)$ counts the positive integers that $x$ takes on $\pts P$. Thus $F_P(x)\le h_P(x)$. We call $x$ \emph{full} for $P$ if equality holds, that is, if every integer from $-h_P(x)$ to $h_P(x)$ occurs.

For $x=(a,b)$ we have $2F_P(x)+1=\pc_P((b,-a))$. Under the hypothesis of Theorem~\ref{main}, we have $F_K=F_L=:F$ on primitive covectors. The support values may still differ. For example, $(1,2)$ takes seven values on each of $(P_1)_{\Z}$ and $(P_2)_{\Z}$. The values are $0,\pm1,\pm2,\pm3$ on the first set and $0,\pm1,\pm2,\pm4$ on the second.

Write $N_P=|\pts P|$. Only finitely many directions are parallel to a difference of two distinct points of $\pts P$. In every other direction the projection is one-to-one on $\pts P$, so $\max_u\pc_P(u)=N_P$ and $N_K=N_L=:N$.

The \emph{discrete covariogram} of $\pts P$ is
\[
 g_P(u)=\#\{p\in\pts P:p+u\in\pts P\}.
\]
If $u$ is primitive, the lattice points of $P$ on a line parallel to $u$ are consecutive. A line with $a\ge1$ such points gives $a-1$ ordered pairs with difference $u$. Summing over the occupied lines gives the identity of Gardner, Gronchi and Zong \cite[Lemma~5.1]{GGZ}
\begin{equation}\label{cov}
 g_P(u)=N_P-\pc_P(u)\qquad (u\ \text{primitive}).
\end{equation}
In particular, $g_K(u)=g_L(u)$ for every primitive $u$. For $M\in\GL(2,\Z)$ we have $\pc_{MP}(Mu)=\pc_P(u)$ and $g_{MP}(Mu)=g_P(u)$, since $M$ preserves the lattice and takes lines parallel to $u$ to lines parallel to $Mu$. It also preserves primitivity. We always apply the same map to both polygons. Since $\pts P=-\pts P$, we can also count sums. Each pair $p,p+u$ gives the ordered pair $(-p,p+u)$ with sum $u$, so
\begin{equation}\label{sums}
 g_P(u)=\#\{(p,q)\in\pts P\times\pts P:p+q=u\}.
\end{equation}

\begin{lem}[The first coordinate]\label{min}
Let $m$ be the minimum of $h_P$ over all primitive covectors. Then $F_P$ has the same minimum and the same minimizers.
\end{lem}
\begin{proof}
Since $P$ has nonempty interior and contains the origin, $1\le F_P(x)\le h_P(x)$. Suppose first that $m=1$. If $h_P(x)=1$, then $F_P(x)=1$. If $F_P(x)=1$, the only levels are $0,\pm H$, where $H=h_P(x)$. Choose a triangle of least positive area with vertices in $\pts P$. Any other lattice point in or on it would give a smaller triangle of positive area. By Pick's theorem \cite{Pick}, its area is $1/2$, so two sides from one vertex form a lattice basis. The values of $x$ on both basis vectors are multiples of $H$. Since $x$ is primitive, $H=1$.

Now let $m\ge2$. Extend $h_P$ to real covectors by the same formula and put $P^\circ=\{\xi:h_P(\xi)\le1\}$. If $\inte(mP^\circ)$ contained a nonzero integer covector, dividing by the gcd of its entries would give a primitive covector with support less than $m$. The integer translates of $\frac m2\inte(P^\circ)$ are disjoint, since an overlap would put the difference of two translation vectors in $\inte(mP^\circ)$ by symmetry and convexity. Reduction modulo $\Z^2$ is then one-to-one on this open set, so $(m/2)^2\area(P^\circ)\le1$. The planar symmetric Mahler inequality $\area(P)\area(P^\circ)\ge8$ \cite{Mahler,MahlerOriginal} and Pick's theorem now give
\begin{equation}\label{area}
 \area(P^\circ)\le 4/m^2,\qquad \area(P)\ge 2m^2,\qquad N_P\ge 2m^2+3.
\end{equation}
For the last bound, $B_P=|\partial P\cap\Z^2|\ge4$ by symmetry and $N_P=\area(P)+B_P/2+1$.

Suppose $F_P(x)\le m$ and put $H=h_P(x)$. We show that $H=m$ and $x$ is full. Complete $x$ to unimodular coordinates and let $\ell(t)$ be the length of the section $x=t$ in the other coordinate. The function $\ell$ is even and concave on $[-H,H]$. At most $2m+1$ integer levels contain a lattice point. One of them contains at least $\lceil N_P/(2m+1)\rceil$ points. Since the central section is longest,
\[
 D:=\ell(0)\ge \left\lceil\frac{N_P}{2m+1}\right\rceil-1\ge \max(2,m-1).
\]
If $H>m$, some integer $c$ between $1$ and $m$ is missing because $H$ itself occurs. If $H=m$ and $x$ is not full, some $c$ between $1$ and $m-1$ is missing. In both cases the section at $c$ has length less than one. Concavity and $D\ge2$ give
\begin{equation}\label{short}
 1>\ell(c)\ge D(1-c/H),\qquad H<2c.
\end{equation}
Take a supporting line to the graph of $\ell$ at $c$. It lies above the graph and has slope $-\alpha\le0$. At $H$ we get $0\le\ell(H)\le\ell(c)-\alpha(H-c)$, so $\alpha\le\ell(c)/(H-c)$. Integrating the line and using $2c>H$ gives
\begin{align*}
 \area(P)&=2\int_0^H\ell(t)\,dt
 \le 2H\ell(c)+\alpha H(2c-H)\\
 &\le \ell(c)\frac{H^2}{H-c}<\frac{H^2}{H-c}.
\end{align*}
For $H=m$ the last bound is at most $m^2$, which contradicts \eqref{area}. If $m\ge3$ and $H>m$, then $m+1\le H<2m$. The function $t^2/(t-m)$ decreases on $(m,2m]$, so
\[
 \frac{H^2}{H-c}\le\frac{H^2}{H-m}\le(m+1)^2<2m^2,
\]
again a contradiction.

The only case left is $m=2$, $H=3$, $c=2$. By \eqref{short}, $D<3$. Concavity gives $\ell(1)\le2\ell(2)-\ell(3)<2$, and $\ell(3)\le\ell(2)<1$. The levels $0,\pm1,\pm3$ then contain at most $3+4+2=9$ lattice points in all, but \eqref{area} gives $N_P\ge11$. This rules out a missing level. Since $F_P\le h_P$, the two functions have the same minimum and minimizers.
\end{proof}

\step{Three rows}
If the common minimum is one, choose a minimizing coordinate $y$ and complete it to unimodular coordinates $(x,y)$. For $P=K,L$, the integer $x$-values on rows $0$ and $1$ form the intervals $[-a,a]$ and $[b,c]$ in $\Z$. Row $-1$ is the negative of row $1$. The differences from row $0$ to row $1$ and from row $-1$ to row $0$ give the same interval. Thus $g_P((v,1))>0$ exactly for $b-a\le v\le c+a$. If this interval contains $S$ integers, then
\[
 S=2a+(c-b+1),\qquad N_P=2a+1+2(c-b+1).
\]
We get $c-b+1=N_P-1-S$, then $a$ from $S$, and finally $b,c$ from the endpoints. Every $(v,1)$ is primitive, so \eqref{cov} gives the same three rows for $K$ and $L$. Their convex hulls agree. We can now assume $m\ge2$.

\begin{lem}[The second coordinate]\label{basis}
Fix a primitive covector $y$ with $h_P(y)=m\ge2$. Among the integer covectors $x$ with $\det(x,y)=1$, the minimizers of $F_P(x)$ and $h_P(x)$ coincide. Each is full. Thus $K,L$ have common unimodular coordinates that are full for both polygons, with the same support values.
\end{lem}
\begin{proof}
All choices of the first coordinate differ by integer multiples of $y$. Choose $x$ with least support $n=h_P(x)\ge m$. Use $(x,y)$ as coordinates and write $O=(0,0)$. For now we may reverse the sign of $y$, since this leaves the family $\{x+ky:k\in\Z\}$ unchanged. Choose the sign so that some lattice point $R=(n,t)$ of $P$ has $t\ge0$. Since $h_P(x-y)\ge n$, a vertex $Q=(n-d,-r)$ maximizing $x-y$ satisfies $0\le d\le r\le m$.

For each integer $0\le i\le d$, the point $(n-i,t-i)$ belongs to $P$. If $d>0$, the heights of $OR$ and $RQ$ at $x=n-i$ satisfy
\[
 t-\frac{ti}{n}\ \ge\ t-i\ \ge\ t-\frac{(t+r)i}{d}.
\]
If $d=0$, we only need $R$. For $d\le i\le n$ the segments $OQ$ and $OR$ lie on opposite sides of the horizontal axis or meet it, so $(n-i,0)\in P$. When $d=n$ this last point is just $O$. This covers all columns from $0$ to $n$, and symmetry gives the rest. Taking $i=t$ also gives $(n-t,0)\in P$.

\step{Shears beyond a minimum}
For a fixed sign of $y$, suppose $x$ minimizes the support and $h_P(x+y)>n$. We show that $F_P(x+ky)>n$ for every integer $k\ge1$.

First suppose we can take $R=(n,t)$ with $t>0$. Use $Q$ as above. We claim that $(0,1)\in P$. Choose a lattice point $(u,m)$ on the top row. If $u\le0$, the segment from it to $R$ meets the vertical axis at height at least one. If $u>0$, join it to $-Q$. For $r\ge1$ both endpoints have height at least one. For $r=0$ we have $d=0$, so the crossing has height $mn/(n+u)\ge m/2\ge1$. In each case the segment from the crossing to $O$ contains $(0,1)$.

The path from $O$ to $(n-t,0)$ and then to $R$ contains the $n+1$ points
\[
 (j,\max\{0,j-n+t\}),\qquad 0\le j\le n.
\]
Their values of $x+ky$ start at zero and strictly increase. The segment from $(0,1)$ to the path point $(n-t+1,1)$ also contains $(n-t,1)$. Its value $n-t+k$ lies strictly between the consecutive path values $n-t$ and $n-t+1+k$.

Now suppose every lattice point on $x=n$ has height at most zero. Since $h_P(x+y)>n$, some vertex $(n-d,r)$ satisfies $r\ge d+1$. The segment from this vertex to a lattice point on $x=n$ crosses the horizontal axis at a first coordinate at least $n-d\ge0$. So $(n-d,0)\in P$. The path from $O$ through $(n-d,0)$ to $(n-d,r)$ has $n-d+r+1\ge n+2$ lattice points. Again $x+ky$ increases strictly along the path.

In both cases we have at least $n+2$ nonnegative values, including zero. Thus $F_P(x+ky)>n$. The function $t\mapsto h_P(x+ty)$ is convex and at least $|t|m-n$. The integers $t$ with $h_P(x+ty)=n$ thus form a finite block of consecutive integers. Apply the shear argument at the right endpoint and use $-y$ at the left endpoint. Every extension outside this interval has $F_P>n$. Inside it we proved $F_P=h_P=n$. By Lemma~\ref{min} we can choose a common $y$ using $F$ alone. The same is now true for $x$.
\end{proof}

\section{Common supporting lines and corner cuts}\label{sec:cut}
\subsection{Propagation and subdivision}
We add new directions to the two found in Lemma~\ref{basis}. At each step we need both polygons to be full in the new direction. Their support values then agree because their counts agree.

\begin{lem}[Propagation]\label{prop}
Let $x,y$ be unimodular coordinates, both full for $P$. Write $m=h_P(x)$ and $n=h_P(y)$. If $(m,n)\notin P$, then $x+y$ is full for $P$.
\end{lem}
\begin{proof}
Suppose that $P$ has no lattice point on $x+y=c$ for some integer $0<c<h_P(x+y)$. The chord of $P$ on this line contains no point with integer $x$, since $y$ would then be an integer too. So for some integer $k$ the whole chord lies in
\[
 k<x<k+1,\qquad c-k-1<y<c-k .
\]
The extrema of both coordinates are integers. Thus $-m\le k<k+1\le m$ and $-n\le c-k-1<c-k\le n$.

All lattice points in $P$ with $x\le k$ lie on the same side of the chord. Otherwise the segment between two of them would meet the chord at $x\le k$. The same holds for $x\ge k+1$. The origin and a maximizing vertex lie on opposite sides, so the two groups lie on opposite sides. If the first were above and the second below, neither could contain a point with $y=c-k$. In fact, on this row $x+y\le c$ in the first group and $x+y>c$ in the second. But $y$ is full. Thus the group with $x\ge k+1$ lies above the chord. Exchanging $x$ and $y$ shows that the group with $y\ge c-k$ also lies above it.

Take lattice points $A=(m,t)$ and $B=(s,n)$ in $P$. Both lie above the chord, and $t<n$, $s<m$ since $(m,n)\notin P$. Exchange the coordinates if needed so that $H=m+t\le s+n$. The chord at level $H$ contains $A$ and $HB/(s+n)$. Their $x$-coordinates differ by at least one, since
\[
 \frac{Hs}{s+n}\le\max(s,0)\le m-1.
\]
The length of a chord measured in the $x$-coordinate is an even, concave function of its level, by symmetry and convexity of $P$. At level $c$ it is therefore at least one. This gives a lattice point on that chord, a contradiction.
\end{proof}

We label each ray in the dual plane by its primitive integer generator. Start with the coordinates from Lemma~\ref{basis} and their negatives in cyclic order. For each consecutive pair $x,y$, let $m=F(x)$ and $n=F(y)$. The lines $x=m$ and $y=n$ support both polygons. If their intersection $p=(m,n)$ belongs to neither polygon, insert $x+y$ between $x$ and $y$. By Lemma~\ref{prop} both polygons are full in this direction, and each new pair is unimodular. Subdivide the opposite cone at the same time.

\step{Why the process stops}
Each cone that needs subdivision contains an outer edge normal of $K$ in its interior. Otherwise the same vertex of $K$ would maximize every form in the open cone. By continuity it would also maximize $x$ and $y$, so it would be $p$.

Consider the finite set of primitive outer edge normals of $K$ and $L$. Give a normal on an existing ray weight zero. Any other normal lies in a unique open cone and has the form $ax+by$ with positive integers $a,b$. Give it weight $a+b$. If we subdivide this cone, the new coefficients are $(a-b,b)$ if $a>b$ and $(a,b-a)$ if $b>a$. If $a=b$, the normal is on the new ray. Thus the total weight drops at every step.

Let $v_i$ be the final list in counterclockwise order. Put
\[
 H=\bigcap_i\{p:v_i(p)\le F(v_i)\}.
\]
The four initial inequalities bound $H$, and $H$ contains $K$ and $L$. Each pair of consecutive lines now meets at a point of $K$ or $L$. We call this point a corner. On any one line, the two neighboring inequalities bound it from opposite sides since consecutive determinants are one. Both corners on the line belong to $H$, so its face is exactly the segment between them, possibly a single point. Thus all vertices of $H$ belong to $K\cup L$ and
\begin{equation}\label{hull}
 H=\ct(K\cup L).
\end{equation}
A corner is \emph{shared} if it belongs to both polygons and \emph{exclusive} if it belongs to just one. If all corners are shared, then $K=L=H$.

\subsection{Counting missing levels}
At an exclusive corner $p=(m,n)$ let $A$ be the polygon containing $p$ and $B$ the other polygon. Measure the depths from the two supporting lines by
\[
 i=m-x,\qquad j=n-y .
\]
In these coordinates $A$ contains $(0,0)$ and $(2m,2n)$. Let $[a(i),b(i)]$ be the interval of $j$-values in $A$ at real depth $i$. The function $a$ is convex and $b$ is concave. Both are nondecreasing since $a$ has its minimum at $0$ and $b$ its maximum at $2m$.

At integer $i$ put $a_i=\lceil a(i)\rceil$ and $b_i=\lfloor b(i)\rfloor$. Each column is occupied since $x$ is full. Set
\[
 C_i=b_i-a_{i+1}+1,\qquad 0\le i<2m.
\]
If $C_i<0$, then the level $j=b_i+1$ would be missing from every column, since both endpoints are nondecreasing. Thus $C_i\ge0$ by fullness of $y$. Symmetry gives $b_i=2n-a_{2m-i}$ and $C_i=C_{2m-1-i}$.

With $w_+=\max(w,0)$, the number of missing positive levels of $kx+y$ on $A$ is
\begin{equation}\label{gaps}
 D(k):=km+n-F(kx+y)=\sum_{i=0}^{m-1}(k-C_i)_+,\qquad k\in\Z_{\ge0}.
\end{equation}
To see this, write $ki+j=km+n-(kx+y)$. In column $i$ the values of $ki+j$ are all integers in $[ki+a_i,ki+b_i]$. These intervals start at $0$ in the first column and end at $2(km+n)$ in the last. Both endpoints are nondecreasing, so each gap between consecutive intervals has size $(k-C_i)_+$ and no other interval fills it. In all, $2F(kx+y)+1$ integers occur and $2D(k)$ are missing. Pairing $C_i$ with $C_{2m-1-i}$ gives \eqref{gaps}. The same formula holds for either polygon whenever both coordinates are full and the polygon contains the two opposite corners.

To test whether successive columns share an integer level, consider
\begin{equation}\label{test}
 G(t)=b(t)-a(t+1),\qquad 0\le t\le2m-1 .
\end{equation}
This function is concave and symmetric about $m-1/2$, so it is nondecreasing up to that point. If $G(t_0)\ge1$, then for every integer $t_0\le i\le m-1$ the interval $[a(i+1),b(i)]$ has length at least one. It contains an integer, so $C_i\ge1$. In particular, \eqref{gaps} gives
\begin{equation}\label{zerotest}
 G(0)\ge1\quad\Longrightarrow\quad D(1)=0 .
\end{equation}

\subsection{The shape of an omitted corner}
The lattice length of a segment with lattice endpoints is the number of primitive steps along it. A segment of lattice length one is primitive.

\begin{prop}[A cut with a unit intercept]\label{cut}
At an exclusive corner we can order $x,y$ so that the points of $B$ nearest the corner on the two supporting lines have depths
\[
 (i,j)=(0,k),\quad (1,0)
\]
for an integer $k\ge1$. They are the endpoints of an edge of $B$. The line $x=m$ meets $B$ in just one point. If $k=1$, so does $y=n$.
\end{prop}
\begin{proof}
Put $\delta=D(1)$. Since $p\notin B$, we have $F(x+y)\le h_B(x+y)<m+n$. So $\delta>0$. By \eqref{gaps}, $\delta$ counts the indices $0\le i<m$ with $C_i=0$. Exchanging $x$ and $y$ leaves $\delta$ unchanged, so $\delta\le\min(m,n)$.

\step{Finding the edge}
Let $k_0$ be the first positive integer for which $k_0x+y$ has a maximizer on $B$ with $x=m$. Such an integer exists since $B$ has finitely many vertices and some have $x=m$. For $1\le k\le k_0$, apply Lemma~\ref{prop} in turn to $x$ and $(k-1)x+y$. Their common corner is absent from $B$ by the choice of $k_0$ and, for $k=1$, by $p\notin B$. So $kx+y$ is full for $B$ throughout this range. In depth coordinates this gives
\[
 D(k)=\min_{(i,j)\in B}(ki+j),\qquad 0\le k\le k_0 .
\]
The minimum of these affine functions of $k$ is concave, and the sum in \eqref{gaps} is convex. Thus the successive differences of $D$ are constant. Since $D(0)=0$, we have $D(k)=k\delta$ on this interval.

The contact on $i=0$ is at $(0,k_0\delta)$. If $k_0>1$, take a point of $B$ with $i+j=\delta$. Then
\[
 k_0\delta\le k_0i+j=k_0\delta-(k_0-1)j.
\]
This forces $j=0$, giving the other contact $(\delta,0)$. If $k_0=1$, repeat the argument with the coordinates exchanged. The new deficit still equals $\delta$ at one. If the new first index exceeds one, we have both contacts in this new order. If both indices equal one, we have both contacts on $i+j=\delta$. In each case we can order the coordinates so that $E=kx+y$ is full for $B$ and the line $ki+j=k\delta$ supports $B$ at $(0,k\delta)$ and $(\delta,0)$.

\step{The unit intercept}
Put $T=h_B(E)=k(m-\delta)+n$. Then
\[
 T-m=(k-1)(m-\delta)+(n-\delta)\ge0.
\]
By \eqref{gaps} the successive differences of $D$ are nondecreasing. Since $F(E)=T$, we have
\begin{equation}\label{increase}
 T+m-F(E+x)=D(k+1)-D(k)\ge D(1)-D(0)=\delta>0 .
\end{equation}

Now use the unimodular coordinates $(E,x)$, both full for $B$. The new depths are
\[
 I=T-E=ki+j-k\delta,\qquad J=m-x=i .
\]
The supporting segment joins $(0,0)$ to $(0,\delta)$ in these depths, and the center is $(T,m)$. Let $[a_B(I),b_B(I)]$ be the interval of $J$-values in $B$. The supporting segment and the segment from $(0,0)$ to the center give
\[
 b_B(0)\ge\delta,\qquad a_B(1)\le m/T\le1 .
\]
If $\delta\ge2$, then $b_B(0)-a_B(1)\ge1$. By \eqref{zerotest} applied to $B$ this would give $T+m-F(E+x)=0$, contrary to \eqref{increase}. Thus $\delta=1$.

If the face of $B$ on $x=m$ had positive length, its lattice endpoints would force it to contain $(I,J)=(1,0)$ as well as $(0,0)$. Then $a_B(1)=0$ and $b_B(0)\ge1$, giving the same contradiction. When $k=1$, exchanging $x$ and $y$ preserves $E=x+y$. We get \eqref{increase} with $y,n$ in place of $x,m$, and the argument in $(E,y)$ gives a single contact on $y=n$ too. Finally, the part of the line $ki+j=k$ in the nonnegative quadrant is exactly the segment joining $(0,k)$ to $(1,0)$. This is the whole edge of $B$.
\end{proof}

\Needspace{10\baselineskip}
\section{Alternation on the common hull}\label{sec:alt}
Every support value in our list is at least two, since we have dealt with the three-row case. At each exclusive corner, $A$ denotes the polygon containing that corner and $B$ the other polygon.

Write $2q$ for the number of rays. Since consecutive determinants are one, their primitive generators satisfy
\begin{equation}\label{coeff}
 v_{i-1}+v_{i+1}=\lambda_i v_i,\qquad \lambda_i\in\Z .
\end{equation}
For $q\ge3$ the angle from $v_{i-1}$ to $v_{i+1}$ is less than $\pi$ by central symmetry. Thus $\lambda_i=\det(v_{i-1},v_{i+1})\ge1$. For $q=2$ the two neighbors are opposite and $\lambda_i=0$. When we exchange $x$ and $y$, we read the list in reverse order. This leaves \eqref{coeff} unchanged.

\begin{prop}[Singleton contacts]\label{singleton}
If only $A$ contains the corner $p=(m,n)$, then each of the lines $x=m$ and $y=n$ meets $A$ only at $p$.
\end{prop}
\begin{proof}
Suppose the face of $A$ on $x=m$ has positive length. Its endpoints are lattice points, so it contains $Q=(m,n-1)$. If the face on $y=n$ also had positive length, it would contain $(m-1,n)$. In the depths of Section~\ref{sec:cut} we would have $b(0)\ge1$ and $a(1)=0$. Then \eqref{zerotest} would give $D(1)=0$, but $p\notin B$ gives $D(1)>0$. So $A$ meets $y=n$ only at $p$.

\step{The next corner}
Let $z=\lambda y-x$ be the generator after $y$, where $\lambda\ge0$. The face of $H$ on $y=n$ has positive length since $B$ meets this line away from $p$. Its other endpoint, the corner for $(y,z)$, belongs only to $B$. At this corner apply Proposition~\ref{cut} to the polygon $A$ that misses it. The contact on $y=n$ is $p$. Call the other contact $R$. In the depths for $(y,z)$ these points have coordinates $(0,r)$ and $(s,0)$, where $r,s$ are positive integers and $\min(r,s)=1$. Thus
\begin{equation}\label{R}
 h_H(z)=\lambda n-m+r,\qquad R=(m-\lambda s-r,n-s).
\end{equation}
Since $-Q\in A$, we have $z(-Q)\le h_H(z)$, or
\begin{equation}\label{boundQ}
 2m\le (2n-1)\lambda+r .
\end{equation}

\step{An integer slope}
We claim that
\begin{equation}\label{slope}
 c:=\lambda+\frac{r-1}{s}\ \in\Z,\qquad \frac{2m}{2n-1}\le c .
\end{equation}
If $r\ge2$, then $s=1$ and $r/(2n-1)\le r-1$ since $n\ge2$. The claim follows from \eqref{boundQ}. If $r=1$, then $c=\lambda$. Since both sides of \eqref{boundQ} are integers, the claim can fail only if $2m=(2n-1)\lambda+1$. In that case
\[
 u=p+Q=(2m,2n-1)
\]
is primitive. The pairs $(p,Q)$ and $(Q,p)$ give $g_A(u)\ge2$ by \eqref{sums}. But two lattice points of $B$ with sum $u$ would both lie on $x=m$, where their ordinates are at most $n-1$. Their sum cannot have ordinate $2n-1$. So $g_B(u)=0$, contrary to \eqref{cov}. This proves \eqref{slope} even when $\lambda=0$.

\step{Ruling out gaps}
Let $[\alpha(j),\beta(j)]$ be the interval of $i$-depths of $A$ at depth $j$. In the original depths $(i,j)$ the points $Q$, $-p$ and $R$ are $(0,1)$, $(2m,2n)$ and $(\lambda s+r,s)$. The segments $[Q,-p]$ and $[p,R]$ give the outer bounds in
\[
 \alpha(j+1)\ \le\ \frac{2mj}{2n-1}
 \ \le\ cj\ \le\ cj+\frac{j}{s}
 \ =\ \lambda j+\frac{rj}{s}\ \le\ \beta(j)
\]
for $0\le j\le\min(s,n-1)$. At each integer $j$ in this range the interval $[\alpha(j+1),\beta(j)]$ contains the integer $cj$. If $s<n-1$, the interval at $j=s$ has length at least one. By \eqref{test} with the coordinates exchanged, the same holds from $s$ to $n-1$. Thus \eqref{gaps} in this order gives $m+n-F(y+x)=0$, contrary to $D(1)>0$. This proves the claim on $x=m$. Exchanging the coordinates proves it on $y=n$.
\end{proof}

\Needspace{9\baselineskip}
\begin{cor}[Alternation]\label{alt}
Suppose the polygons in Theorem~\ref{main} are distinct and have identical projection counts. Then $H$ has $2q$ vertices with $q\ge4$ even. In counterclockwise order, consecutive primitive edge directions have determinant one. The two polygons are the convex hulls of the two alternating classes of vertices. Each polygon has primitive edges, and its lattice points are the interior lattice points of $H$ together with its own vertices.
\end{cor}
\begin{proof}
Start at an exclusive corner. On each of the two supporting lines, the other polygon has a different contact. So both faces of $H$ have positive length. By Proposition~\ref{singleton} the two neighboring corners belong only to the other polygon. Continuing around $H$ shows that all faces in the list have positive length and the corners alternate. Each polygon meets each supporting line at just one endpoint of the face.

Opposite vertices belong to the same polygon, so $q$ is even. If $q=2$, then $H$ is a rectangle in the coordinates $x,y$. At a missing corner the polygon would meet the two supporting lines at the neighboring vertices, with intercepts $2m$ and $2n$. Neither is one, contrary to Proposition~\ref{cut}. Thus $q\ge4$. Rotating the primitive outer normals through a right angle gives the primitive edge directions and preserves determinants.

Fix one polygon. At each vertex of $H$ that it misses, Proposition~\ref{cut} gives an edge joining the two neighboring vertices. These chords bound the convex hull of the retained vertices. The polygon contains all those vertices and lies in the inner half-plane of each chord, so it equals their convex hull.

Each chord cuts off a triangle with legs $1,k$ in unimodular depth coordinates. Its hypotenuse is primitive, and all lattice points of the triangle lie on its legs. These legs are on $\partial H$, so no interior lattice point of $H$ is lost. Each polygon meets the line of an edge of $H$ at just one endpoint, so neither contains a point in the relative interior of the edge. The edges of the two polygons are primitive, so
\[
 (\inte K)\cap\Z^2=(\inte L)\cap\Z^2=(\inte H)\cap\Z^2 .\qedhere
\]
\end{proof}

\Needspace{22\baselineskip}
\section{Excluding hulls with twelve or more vertices}\label{sec:col}
\begin{figure}[htbp]
\centering
\begin{minipage}[b]{.47\linewidth}\centering
\begin{tikzpicture}[scale=1.06]
\gridbox
\draw[draw=muted,densely dashed,line width=.85pt,fill=sea!4](-2,0)--(0,-2)--(1,-2)--(2,-1)--(2,0)--(0,2)--(-1,2)--(-2,1)--cycle;
\draw[sea,line width=.95pt] (2,0)--(-1,2)--(-2,0)--(1,-2)--cycle;
\draw[ochre,line width=.95pt] (0,2)--(-2,1)--(0,-2)--(2,-1)--cycle;
\corepts
\foreach \p in {(2,0),(-1,2),(-2,0),(1,-2)}\fill[sea]\p circle(2.6pt);
\foreach \p in {(0,2),(-2,1),(0,-2),(2,-1)}\fill[ochre]\p ++(-.075,-.075) rectangle ++(.15,.15);
\foreach \p in {(1,1),(-1,-1)}\draw[muted,fill=white,line width=.8pt]\p circle(2.35pt);
\end{tikzpicture}\par\smallskip
{\small\textbf{(a)} $P_1,P_2$ with equal counts}
\end{minipage}\hfill
\begin{minipage}[b]{.51\linewidth}\centering
\begin{tikzpicture}[scale=.707]
\draw[step=1,black!18,line width=.35pt](-3,-3)grid(3,3);
\draw[draw=muted,densely dashed,line width=.85pt,fill=sea!4](-2,-3)--(-1,-3)--(1,-2)--(2,-1)--(3,1)--(3,2)--(2,3)--(1,3)--(-1,2)--(-2,1)--(-3,-1)--(-3,-2)--cycle;
\draw[sea,line width=.95pt] (-2,-3)--(1,-2)--(3,1)--(2,3)--(-1,2)--(-3,-1)--cycle;
\draw[ochre,line width=.95pt](-1,-3)--(2,-1)--(3,2)--(1,3)--(-2,1)--(-3,-2)--cycle;
\foreach \p in {(-2,-3),(1,-2),(3,1),(2,3),(-1,2),(-3,-1)}\fill[sea]\p circle(2.6pt);
\foreach \p in {(-1,-3),(2,-1),(3,2),(1,3),(-2,1),(-3,-2)}\fill[ochre]\p ++(-.112,-.112) rectangle ++(.224,.224);
\foreach \x in {-2,...,2}\fill[ink](\x,0)circle(1.55pt);
\foreach \x in {-1,...,2}{\fill[ink](\x,1)circle(1.55pt);\fill[ink]({-\x},-1)circle(1.55pt);}
\foreach \x in {0,1,2}{\fill[ink](\x,2)circle(1.55pt);\fill[ink]({-\x},-2)circle(1.55pt);}
\end{tikzpicture}\par\smallskip
{\small\textbf{(b)} Two hexagons with unequal counts}
\end{minipage}
\caption{The dashed line outlines the common hull. Large circles and squares mark the two sets of vertices. Small dark dots mark the common interior lattice points. The open circles in (a) belong to neither polygon. Both grids have unit spacing.}\label{fig:alt}
\end{figure}
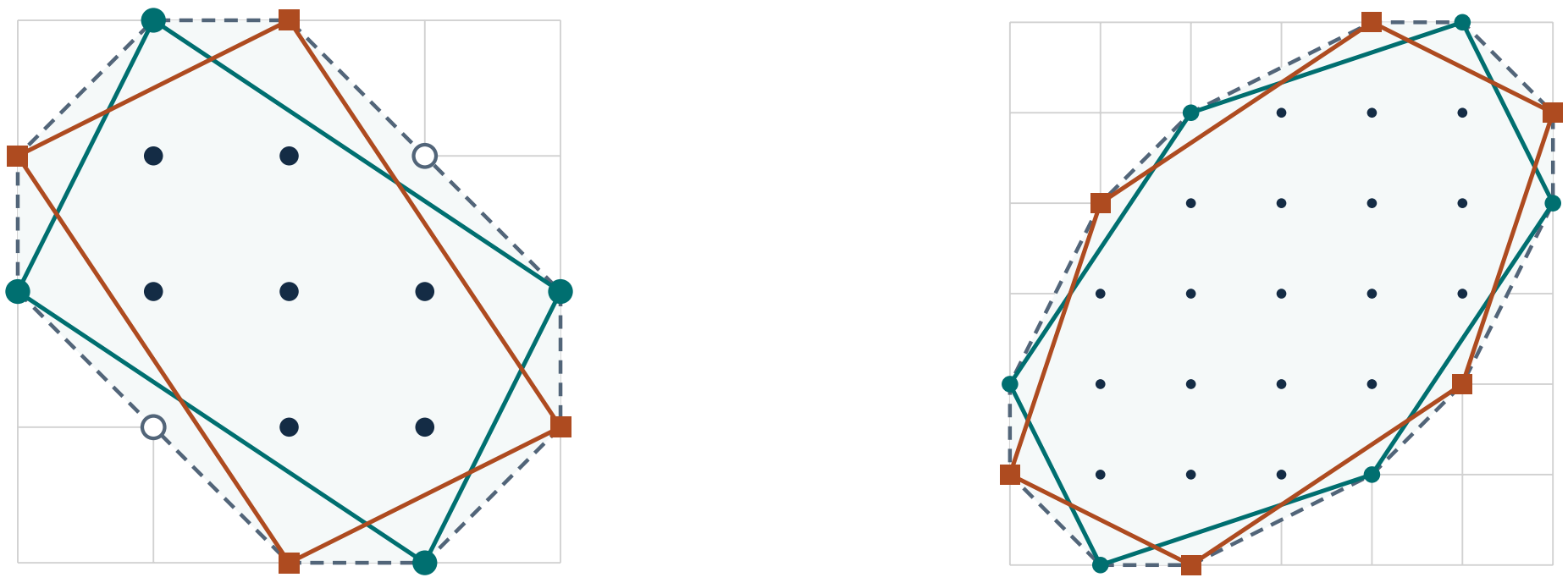

Two hexagons can share all their interior lattice points and have alternating vertices on their joint convex hull. In Figure~\ref{fig:alt}(b), one projection count separates them.

The first six vertices of this dodecagon, in order, are
\[
 (-2,-3),\ (-1,-3),\ (1,-2),\ (2,-1),\ (3,1),\ (3,2).
\]
The next six are their negatives. Number the vertices from zero and take the convex hulls $A$ and $B$ of the even and odd vertices, respectively. Each side of the dodecagon is primitive, and each pair of consecutive side vectors has determinant one. The two vectors on either side of the first add up to $(1,-1)+(2,1)=3(1,0)$, so $\lambda_0=3$. Each cut removes a unimodular triangle. The two hexagons thus have the same interior lattice points.

On the rows $y=0,1,2$ the $x$-coordinates of these points run through the integers in $[-2,2]$, $[-1,2]$, $[0,2]$, respectively. The negative rows follow by symmetry. On these five rows $x+3y$ takes exactly the integers from $-8$ to $8$. The vertices of $A$ add only $\pm11$, while those of $B$ add $\pm9$ and $\pm10$. So
\[
 \pc_A((3,-1))=19,\qquad \pc_B((3,-1))=21.
\]

To compare the counts in general, we use shifts of the form $(-1,v)$. Each shift is primitive and takes one column to the next. For large enough $v$, a second difference counts the pairs of adjacent columns that stop overlapping at that shift.

\begin{lem}[Adjacent columns]\label{column}
Let $K,L$ be distinct origin-symmetric convex lattice polygons with equal projection counts in every lattice direction. If the hull in Corollary~\ref{alt} has $2q\ge12$ vertices, then every coefficient $\lambda_i$ in \eqref{coeff} is at most two.
\end{lem}
\begin{proof}
For $v_i=(\alpha_i,\beta_i)$ write $t_i=(-\beta_i,\alpha_i)$. These are the primitive edge directions of $H$ in counterclockwise order. By \eqref{coeff},
\[
 t_{i-1}+t_{i+1}=\lambda_i t_i.
\]
Suppose $\lambda_i=b+1$ with $b\ge2$.

\step{Coordinates near the edge}
Let $s$ be the lattice length of edge $i$ and $k,r$ the lengths of the preceding and following edges. We may assume $r\le k$. If needed, reflect both polygons in a coordinate axis and number the edges again in counterclockwise order. This swaps the neighboring lengths and leaves the coefficient of the chosen edge unchanged.

Since $t_{i-1},t_i$ form a lattice basis, a unimodular map takes them to $(1,1),(0,1)$. It takes $t_{i+1}$ to $(-1,b)$. Translate both polygons by the same lattice vector so that edge $i$ runs from $(0,0)$ to $(0,s)$ on the right of $H$. Let $A$ be the polygon containing $(0,s)$ and $B$ the other polygon. Their common center may have moved, but translation leaves the difference counts in \eqref{cov} unchanged.

Write $j=-x$ and let $[0,M]$ be its range on $H$. The section at $x=-j$ has lower and upper ordinates $U(j),T(j)$. The function $U$ is convex and $T$ is concave. If the center is $(-M/2,D_0/2)$, then $U(j)=D_0-T(M-j)$. The two neighboring edges give
\[
 T(j)=s+bj\quad(0\le j\le r),\qquad U(j)=-j\quad(0\le j\le k).
\]
By \eqref{coeff}, the next primitive direction after $(-1,b)$ is $d(-1,b)-(0,1)=(-d,db-1)$, where $d=\lambda_{i+1}\ge1$. This edge spans at least $d$ horizontal units, so
\begin{equation}\label{next}
 T(r+1)=s+br+b-1/d .
\end{equation}
The two vertical edges are opposite. The upper chain between them has $q-1\ge5$ edges, each with strictly increasing $j$. Its first edge spans $r$ horizontal units. Its last is opposite the edge preceding the chosen one, so it spans $k$ units. Each of the other $q-3$ edges spans at least one. Thus
\[
 M\ge r+k+q-3\ge2r+3 .
\]

\step{Overlaps of adjacent columns}
The height $T(j)-U(j)$ is concave. It equals $s$ at both ends and has initial slope $b+1>0$, so it exceeds $s\ge1$ for $0<j<M$. Each interior integer column therefore contains a lattice point strictly between its endpoints. By Corollary~\ref{alt}, all such points belong to both polygons.

For $V=A,B$, let $U^V_j,T^V_j$ be the smallest and largest lattice ordinates of $V$ in column $j$. Taking the first and last integers strictly inside the section of $H$ gives
\begin{equation}\label{round}
 T(j)-1\le T^V_j\le T(j),\qquad U(j)\le U^V_j\le U(j)+1\quad(0<j<M).
\end{equation}
For $0<j<M$, the difference $T(j)-T^V_j$ is one exactly when $T(j)$ is an integer and the upper endpoint is missing from $V$. At $j=0,M$ each polygon contains just one endpoint, so the same bounds hold with $s$ in place of one.

The initial slope of $T$ is $b$. By concavity, $T(j)-T(j-1)\le b$, and the formula for $U$ gives $U(j)-U(j-1)\le b$ as well. Since $0\le T(j)-T^V_j\le s$ and $0\le U^V_j-U(j)\le s$ at every integer column,
\[
 T^V_j-T^V_{j-1}\le b+s,\qquad U^V_j-U^V_{j-1}\le b+s.
\]
For any integer $v\ge b+s$, the shift $(-1,v)$ takes each endpoint of column $j-1$ to or above the corresponding endpoint of column $j$. The overlap, if nonempty, runs from $U^V_{j-1}+v$ to $T^V_j$. Summing over $j$ gives
\begin{equation}\label{atom}
 g_V((-1,v))=\sum_{j=1}^M(c^V_j-v)_+,\qquad
 c^V_j=T^V_j-U^V_{j-1}+1.
\end{equation}
Put $f_V(v)=g_V((-1,v))$. For every integer $z\ge b+s+1$ we can use \eqref{atom} at $z-1,z,z+1$. The second difference of $(c-v)_+$ at $z$ is one if $c=z$ and zero otherwise. Hence
\begin{equation}\label{diff}
 f_V(z-1)-2f_V(z)+f_V(z+1)=\#\{j:c^V_j=z\}.
\end{equation}
All three shifts are primitive, so \eqref{cov} gives the same multiplicity for $A$ and $B$.

\step{A bound for the middle indices}
For $1\le j\le M$ put $j'=M+1-j$. Central symmetry gives $U^V_{j-1}=D_0-T^V_{j'}$, so
\begin{equation}\label{paired}
 c^V_j=T^V_j+T^V_{j'}-D_0+1=c^V_{j'} .
\end{equation}
The function
\[
 W(u)=T(u)-U(u-1)=T(u)+T(M+1-u)-D_0
\]
is concave and symmetric on $[1,M]$. For $r+1\le j\le M-r$ we have $W(j)\ge W(r+1)$. Since $r\le k$, we have $U(r)=-r$, and \eqref{next} gives $W(r+1)=s+(b+1)r+b-1/d$. Both $j$ and $j'$ are interior columns. By \eqref{round} and \eqref{paired},
\begin{equation}\label{middle}
 c^V_j\ge W(j)-1\ge W(r+1)-1\ge s+(b+1)r+b-2.
\end{equation}

\step{Case $r\ge2$}
In column zero the only ordinates are $s$ for $A$ and $0$ for $B$. For $1\le j<r$ the two endpoints of the section of $H$ lie strictly inside edges, so neither polygon contains them. Thus $T^V_j=s+bj-1$ and $U^V_j=-j+1$. The upper endpoint at $r$ is the next vertex after $(0,s)$ and belongs to $B$. Hence $T^B_r=s+br$ and $T^A_r=s+br-1$. Substituting in \eqref{atom} gives
\[
\renewcommand{\arraystretch}{1.18}
\begin{array}{c|cc}
 j&c^A_j&c^B_j\\ \hline
 1& b & s+b\\
 2\le j<r &s+(b+1)j-2&s+(b+1)j-2\\
 r&s+(b+1)r-2&s+(b+1)r-1
\end{array}
\]
Since $c^A_r-(b+s)=(b+1)(r-1)-1>0$, we can use \eqref{diff} at $z=c^A_r$. Every entry of $B$ before $r$ is smaller than $z$, and $c^B_r=z+1$. The middle entries are at least $z+b$ by \eqref{middle}. By \eqref{paired} the last $r$ entries repeat the first $r$ in reverse order. Thus $B$ has no entry equal to $z$, a contradiction.

\step{Case $r=1$}
The upper vertex at $j=1$ belongs to $B$. We get $c^A_1=b$ and $c^B_1=s+b+1=:z$. If $b\ge3$, every middle entry is at least $s+2b-1>z$ by \eqref{middle}. So $B$ has the value $z$ at $1,M$ and $A$ has it nowhere, contrary to \eqref{diff}.

\step{The remaining case $r=1$, $b=2$}
Now $z=s+3$. We show that every middle index with $c^A_j=z$ also has $c^B_j=z$. Suppose $2\le j\le M-1$ and $c^A_j=z$. By \eqref{middle},
\[
 s+3=c^A_j\ge W(j)-1\ge W(2)-1\ge s+3.
\]
Thus $W(j)=W(2)$ and $c^A_j=W(j)-1$. By \eqref{paired}, the two differences $T(j)-T^A_j$ and $T(j')-T^A_{j'}$ add up to two. Each is at most one by \eqref{round}, so both equal one. The two upper endpoints are lattice points missing from $A$.

If $2<j<M-1$, let $L$ be the affine function that agrees with $T$ at $2$ and $M-1$. Concavity gives $T\ge L$ on this interval. Since $W(j)=W(2)$,
\[
 T(j)+T(j')=T(2)+T(M-1)=L(j)+L(j') .
\]
Thus $T$ agrees with $L$ at both $j$ and $j'$. The two upper endpoints lie strictly inside the chord between the upper endpoints at $2$ and $M-1$, so neither is a vertex of $H$.

If $j=2$ or $M-1$, the columns in question are $2$ and $M-1$. The upper endpoints at $1$ and $M$ are vertices of $B$. The first follows $(0,s)$ and the second is opposite $(0,0)$. Along the upper chain the column indices of the vertices are strictly increasing integers. A vertex at $2$ would be adjacent to the vertex at $1$, and a vertex at $M-1$ to the vertex at $M$. Either would belong to $A$, which is impossible.

In both cases the two upper endpoints are boundary lattice points of $H$ that are not vertices. By Corollary~\ref{alt} they are missing from $B$ as well. Thus $T^B_j=T^A_j$ and $T^B_{j'}=T^A_{j'}$, so $c^B_j=z$ by \eqref{paired}. But $B$ also has the value $z$ at $1,M$, where $A$ has the value $b$. This contradicts \eqref{diff}.
\end{proof}

\Needspace{12\baselineskip}
\begin{prop}[The hull is an octagon]\label{oct}
Let $K,L$ be distinct origin-symmetric convex lattice polygons with equal projection counts in every lattice direction. Then $H$ has eight vertices and $K,L$ are parallelograms.
\end{prop}
\begin{proof}
Suppose $q\ge6$. By \eqref{coeff} and Lemma~\ref{column}, every $\lambda_i$ is one or two. We use the argument of Higashitani and Masuda \cite[Lemma~1.3]{HM}. Choose a primitive edge direction $t_0$ of maximal Euclidean norm. Since $t_{-1}$ and $t_1$ are not parallel, the strict triangle inequality gives
\[
 \lambda_0\|t_0\|=\|t_{-1}+t_1\|<\|t_{-1}\|+\|t_1\|\le2\|t_0\|.
\]
So $\lambda_0=1$. Let $j>0$ be the next index with $\lambda_j=1$. Central symmetry gives $j\le q$. We have $t_1=t_0-t_{-1}$, and for $1\le i<j$ we have $t_{i+1}-t_i=t_i-t_{i-1}$. Thus
\[
 t_i=t_0-i t_{-1}\quad(0\le i\le j),\qquad
 t_{j+1}=t_j-t_{j-1}=-t_{-1}.
\]
Opposite directions are exactly $q$ indices apart. Since $j+2\le q+2<2q$, we get $j+2=q$. Then $t_{j+2}=-t_0$, so
\[
 \lambda_{j+1}t_{j+1}=t_j+t_{j+2}=-j t_{-1}=j t_{j+1}.
\]
This gives $q-2=j=\lambda_{j+1}\le2$, contrary to $q\ge6$. By Corollary~\ref{alt}, $q$ is even and at least four. Thus $q=4$, and the two polygons are centrally symmetric quadrilaterals, hence parallelograms.
\end{proof}

\Needspace{11\baselineskip}
\section{The exceptional octagon}\label{sec:end}
\subsection{Determining the edge lengths}
\begin{proof}[Proof of Theorem~\ref{main}, necessity]
Suppose $K\ne L$. By Corollary~\ref{alt} and Proposition~\ref{oct}, the vertices of the octagon $H$ belong alternately to the parallelograms $K$ and $L$.

Choose a primitive edge direction $t_0$ of greatest Euclidean norm. Applying the strict triangle inequality to $t_{-1}+t_1=\lambda_0t_0$ from \eqref{coeff} gives $\lambda_0<2$. Since $\lambda_0$ is a positive integer, $t_0=t_{-1}+t_1$. Now $\det(t_{-1},t_1)=\det(t_{-1},t_0)=1$, so we can take $t_{-1}=(1,0)$ and $t_1=(0,1)$. Only $t_2=(u,v)$ lies between $t_1$ and $t_3=-t_{-1}$. The two adjacent determinants give $-u=v=1$. Starting with the edge parallel to $t_{-1}$, we get the four edge vectors
\begin{equation}\label{lengths}
 a(1,0),\qquad b(1,1),\qquad c(0,1),\qquad d(-1,1),
\end{equation}
followed by their negatives. Here $a,b,c,d$ are positive integers. At each vertex, at least one of the two incident edges has lattice length one by Proposition~\ref{cut} and Corollary~\ref{alt}.

Number the vertices $w_0,\ldots,w_7$ so that $w_1-w_0=a(1,0)$. The sum in \eqref{lengths} is $w_4-w_0=-2w_0$. Since $w_0$ is a lattice point,
\[
 w_0=-\tfrac12(a+b-d,b+c+d),\qquad a\equiv c\equiv b+d\pmod 2 .
\]
If $b=d=1$, then $a,c$ are even. If either $b$ or $d$ exceeds one, its two neighbors give $a=c=1$, so $b,d$ have opposite parity.

\step{Case $b=d=1$}
Put $m=a/2+1$ and $n=c/2+1$. Both are at least two. Let $A$ have the odd-indexed vertices and $B$ the even-indexed ones. Then
\[
 w_1=(m-1,-n),\qquad w_3=(m,n-1),\qquad w_5=(-m+1,n).
\]
At $x=m-1$, the segment $[w_3,w_5]$ has height at least $n-1$. Since $-n\le3-n\le n-1$, the point $(m-1,3-n)$ lies in $A$. Thus two points of $\pts A$ have the primitive sum
\[
 (m,n-1)+(m-1,3-n)=(2m-1,2).
\]
In $\pts B$, a sum with first coordinate $2m-1$ must use $w_2=(m,1-n)$, the only point on $x=m$. The other point has height at most $n$, so the sum has height at most one. This contradicts \eqref{cov} and \eqref{sums}.

\step{Case $a=c=1$}
We may assume $b<d$. If $b>d$, replace $w_i$ by $Rw_{1-i}$, where $R(x,y)=(-x,y)$ and indices are taken modulo eight. This swaps $b$ and $d$ in \eqref{lengths}.

Write $X=x+y$ and $Y=y-x$. The determinant of this map is two. Its image lattice consists of the integer pairs with $X\equiv Y\pmod 2$, so we will test primitivity in the original coordinates. Let $A$ have the even-indexed vertices and $B$ the odd-indexed ones. In $(X,Y)$ coordinates their vertex sets are
\[
 \begin{array}{ll}
 A:\ \pm(b+1,d),& \pm(b,-d-1),\\
 B:\ \pm(b+1,-d),& \pm(b,d+1).
 \end{array}
\]
Take any odd $v$ with $3\le v\le2d-1$. The point $(b,v-d)$ belongs to the image lattice because $b$ and $d$ have opposite parity. It lies in $A$ since $-d-1\le v-d\le d$ and the edge from $(b+1,d)$ to $(-b,d+1)$ reaches height at least $d$ at $X=b$. Adding $(b+1,d)$ gives $(2b+1,v)$. In $B$ this sum would have to use $(b+1,-d)$, the only point with $X=b+1$. The other summand has $Y\le d+1$, so $v\le1$.

In the original lattice this sum is
\[
 u=\bigl((2b+1-v)/2,(2b+1+v)/2\bigr).
\]
If $b\ge2$, take $v=2b-1$ to get $u=(1,2b)$. If $b=1$ and $d\ge3$, take $v=5$ to get $u=(-1,4)$. Both choices lie in the required range and give a primitive $u$. Again \eqref{cov} and \eqref{sums} rule out both cases.

Only $(b,d)=(1,2)$ remains. Substituting in the two vertex sets and using $x=(X-Y)/2$, $y=(X+Y)/2$ gives $A=P_2$ and $B=P_1$.
\end{proof}

\Needspace{13\baselineskip}
\subsection{The common projection counts}
\begin{proof}[Proof of Theorem~\ref{main}, converse]
The three polygons have the same set of interior lattice points,
\[
 \mathcal C=\{0,\pm(1,0),\pm(0,1),\pm(1,-1)\}.
\]
To see this, write $p$ in the basis $a,b$. Then $p$ lies inside $\ct\{\pm a,\pm b\}$ exactly when $|\det(p,b)|+|\det(a,p)|<|\det(a,b)|$. Each point of $\mathcal C$ satisfies this inequality for each $P_i$. Each polygon has area eight and four primitive sides, so Pick's theorem gives exactly seven interior lattice points.

\Needspace{11\baselineskip}
Let $V_1$ be the vertex set of $P_1$. Each unordered pair of points with difference $\pm u$ contributes one to $g_{P_1}(u)$. The table gives the counts for each vector in a row, grouped by the endpoints of the pairs.
\begin{center}\small
\begin{tabular}{@{}lrrrr@{}}
\toprule
Primitive $u$ up to sign & $\mathcal C,\mathcal C$ & $\mathcal C,V_1$ & $V_1,V_1$ & $g_{P_1}(u)$\\
\midrule
$(1,0),\ (0,1),\ (1,-1)$ & 4 & 2 & 0 & 6\\
$(1,-2),\ (1,1),\ (2,-1)$ & 2 & 2 & 0 & 4\\
$(2,1),\ (2,-3),\ (3,-1),\ (1,-3)$ & 0 & 2 & 0 & 2\\
$(3,-2),\ (1,2)$ & 0 & 0 & 2 & 2\\
All other primitive $u$ & 0 & 0 & 0 & 0\\
\bottomrule
\end{tabular}
\end{center}
Of the $21$ unordered pairs in $\mathcal C$, only the three antipodal pairs have nonprimitive differences. For the mixed pairs, subtract the points of $\mathcal C$ from $(2,0)$ and $(-1,2)$. Up to sign the primitive differences are
\[
\begin{array}{c|l}
 (2,0)&(1,0),\ (2,-1),\ (2,1),\ (1,1),\ (3,-1)\\
 (-1,2)&(1,-2),\ (1,-3),\ (1,-1),\ (2,-3),\ (0,1).
\end{array}
\]
The opposite vertices give the same lists. Among pairs of vertices, the four sides give primitive differences and the two diagonals do not.

The maps $S_1(x,y)=(y,x)$ and $S_2(x,y)=(x+y,-y)$ act on the triple as the transpositions $(1\,2)$ and $(2\,3)$, respectively. Applying the maps to the listed vectors up to sign shows that each map preserves every level set of $g_{P_1}$ on primitive vectors. The two rows with value two form one such set. Since $P_2=S_1P_1$ and $P_3=S_2S_1P_1$, the identity $g_{MP_1}(Mu)=g_{P_1}(u)$ gives the same primitive difference counts for all three polygons. Each has eleven points, so \eqref{cov} gives the same projection counts. The two transpositions generate all six permutations, so one unimodular map takes any given pair to $\{P_1,P_2\}$.
\end{proof}

\Needspace{10\baselineskip}
\subsection{Counting solutions in fixed coordinates}
\begin{cor}[Number of solutions for fixed data]\label{fiber}
Among origin-symmetric convex lattice polygons in the plane, each realizable projection function $\pc$ has either one or three solutions in the given coordinates. If it has three, a single unimodular map takes them to $\{P_1,P_2,P_3\}$.
\end{cor}
\begin{proof}
Suppose there are two distinct solutions. Use Theorem~\ref{main} to take them to $P_1,P_2$, applying the same change of coordinates to all solutions. The new data also admit $P_3$ by the converse.

Let $P\ne P_1$ be any solution for the new data. By Theorem~\ref{main}, some $M\in\GL(2,\Z)$ takes $\{P_1,P\}$ to $\{P_1,P_2\}$. Since $P_1$ and $P_2$ have the same primitive difference counts and $g_{MP_1}(Mu)=g_{P_1}(u)$, the matrix $M$ preserves
\[
 S=\{u:\ u\text{ primitive},\ g_{P_1}(u)=6\}
   =\{\pm(1,0),\pm(0,1),\pm(1,-1)\}.
\]
Both columns of $M$ and their difference lie in $S$. If the first column is $(1,0)$, the second must be $(0,1)$ or $(1,-1)$. The maps $S_1,S_2,-I$ act transitively on $S$ since $S_1(1,0)=(0,1)$ and $S_2(0,1)=(1,-1)$. So each of the six choices for the first column allows at most two choices for the second.

Products of $S_1$ and $S_2$ give all six permutations of the triple. For each such product, its negative also preserves $S$ and gives the same permutation by origin symmetry. This gives twelve distinct matrices, the full set of unimodular matrices preserving $S$. Thus $M^{-1}$ permutes the triple, and $P$ belongs to it.
\end{proof}

\Needspace{12\baselineskip}
\begin{cor}[An extremal criterion]\label{extrema}
A realizable projection function $\pc$ has three solutions in the given coordinates if and only if
\[
 \min_{u\in\Z^2\setminus\{0\}}\pc(u)=5
 \qquad\text{and}\qquad
 \max_{u\in\Z^2\setminus\{0\}}\pc(u)=11 .
\]
In all other cases the solution is unique.
\end{cor}
\begin{proof}
For the triple, the table and \eqref{cov} give a minimum of $11-6=5$ and a maximum of eleven. A unimodular change of coordinates permutes the primitive directions, so Corollary~\ref{fiber} gives necessity.

Now suppose the extrema are five and eleven. Let $P$ realize $\pc$. The maximum gives $N_P=11$, and Lemma~\ref{min} gives $m=(5-1)/2=2$. With $B_P=|\partial P\cap\Z^2|\ge4$, \eqref{area} and Pick's theorem give
\[
 8\le\area(P)=10-\tfrac12 B_P\le8 .
\]
Thus $B_P=4$. By symmetry $P$ is a parallelogram with four primitive sides. Its vertices $\pm a,\pm b$ satisfy $2|\det(a,b)|=\area(P)=8$.

Modulo two, $a$ and $b$ are dependent because their determinant is even. They are distinct because $a-b$ is primitive. Over $\mathbb F_2$ this means that exactly one of them is zero, say $a$. Then $D=\gcd(|a_1|,|a_2|)$ is even. Complete $a/D$ to a lattice basis. In these coordinates $a=(D,0)$ and $D\,|b_2|=4$. If $D=4$, the second coordinate has support one, which contradicts $m=2$. Hence $D=2$. Choose the sign of $b$ so that $b=(t,2)$. The integer $t$ is odd since $b$ is nonzero modulo two. The shear
\[
 (x,y)\longmapsto\bigl(x-\tfrac{t+1}{2}y,y\bigr)
\]
takes $P$ to $P_1$. The transformed data admit the whole triple, and Corollary~\ref{fiber} rules out any other solution.
\end{proof}

\Needspace{14\baselineskip}
\begin{acknowledgments}
This work was supported by the National Natural Science Foundation of China, Grant\#62535007 and Huazhong University of Science and Technology fundings \#5003011074.

The authors are grateful to Professor C. Zong and Professor R. J. Gardner for helpful discussions on related problems. During a stay at the Hausdorff Research Institute for Mathematics, Bonn, the second author formulated the proof strategy and established several of the intermediate results along that strategy.

The authors also acknowledge the use of GPT-6.3 (OpenAI), which supplied a new classification method resolving the vertex-disjointness issue arising in this proof strategy, thereby leading to a complete solution of the problem. All authors have checked the details of the final proof and take full responsibility for the final manuscript.
\end{acknowledgments}

\end{document}